\documentclass{amsart}
\usepackage{tssal-paper}

\title{A Gaussian lower bound construction for the sum-difference constant}
\author{Tristan Shin}
\address{Department of Mathematics, University of California, San Diego, 9500 Gilman Drive, La Jolla, CA 92093, USA}
\email{trshin@ucsd.edu}
\date{19 Dec 2026}

\begin{document}

\begin{abstract}
	For the sum-difference constant $SD(R;s)$ of interest in the arithmetic Kakeya problem, we show that
	\[
		SD\left(\{0,1,\infty\};\frac{a}{b}\right)
		\geq 2-\frac{\log(4/3)}{\log(a^2-ab+b^2)+\log(4/3)}
	\]
	for relatively prime $a$ and $b$ with $\frac{a}{b}\notin\{0,1,\infty\}$. This improves the lower bound on $SD(\{0,1,\infty\};-1)$ to $\frac{\log12}{\log4}=1.79248{\dots}$. This is done by establishing an entropy approximation result to formulate a continuous equivalent on which we apply a Gaussian construction.
\end{abstract}

\maketitle

\section{Introduction} \label{sec:intro}

For a finite subset $R$ of slopes in $\QQ\cup\{\infty\}$ ($\card{R}\geq2$) and a slope $s$ not in $R$, the \vocab{sum-difference constant} $SD(R;s)$ is defined as the infimum of all $\beta\in\RR$ such that
\[
	H[\pi_s(X,Y)]
	\leq \beta\max_{r\in R} H[\pi_r(X,Y)]
\]
for all random variables $(X,Y)$ on $\ZZ^2$ with finite support, where $\pi_r(x,y)\coloneqq x+ry$ for $r\in\QQ$ and $\pi_\infty(x,y)\coloneqq y$ and $H[Z]$ denotes the Shannon entropy of the random variable $Z$.

If $R$ has two slopes, then $SD(R;s)=2$. Adding more slopes can only decrease the sum-difference constant, but by taking either $X$ or $Y$ to be deterministic we can see that $SD(R;s)\geq1$. The question of how low $SD(R;s)$ can get leads to the arithmetic Kakeya conjecture of Katz and Tao \cite{KT02}, which states (as reformulated by Green and Ruzsa \cite{GR19}) that
\[
	\inf_{R,s} SD(R;s)
	= 1.
\]

Upper bounds on $SD(R;s)$ amount to establishing entropy inequalities. Bourgain \cite{Bou99} showed that\footnote{The sum-difference constant is invariant under projective transformations on $\QQ\cup\{\infty\}$, so we can fix three values of slopes. It is conventional to fix $0,\infty\in R$ and $s=-1$, but in this paper it is convenient to fix $0,1,\infty\in R$ assuming $\card{R}\geq3$.} $SD(\{0,1,\infty\};-1)\leq2-\frac{1}{13}$. Throughout the following decades, various work improved this with the current claimed upper bound standing at $1.820891{\dots}$ \cite{Eri26}. For the infimum, Katz and Tao \cite{KT02} showed that $\ds\inf_{R,s} SD(R;s)\leq\alpha$ where $\alpha=1.67513{\dots}$ is the solution to $\alpha^3-4\alpha+2=0$ with $1<\alpha<2$.

In the other direction, lower bounds on $SD(R;s)$ amount to constructions of random variables $(X,Y)$ with ratio between $H[\pi_s(X,Y)]$ and $\ds\max_{r\in R} H[\pi_r(X,Y)]$ large. Ruzsa used a simple construction supported on only three points to show that $SD(\{0,1,\infty\};-1)\geq\frac{\log27}{\log(27/4)}=1.72598{\dots}$ as demonstrated in \cite{Lem15}. Following this, computational methods were deployed to find larger constructions which eventually gave $SD(\{0,1,\infty\};-1)\geq1.77898884{\dots}$ \cite{See26} \cite{DIT26}.

Our main result is a noncomputational improvement on this lower bound that extends to arbitrary $s$.
\begin{theorem} \label{thm:sd_improvement}
	Let $a$ and $b$ be relatively prime integers with $\frac{a}{b}\notin\{0,1,\infty\}$. Then
	\[
		SD\left(\{0,1,\infty\};\frac{a}{b}\right)
		\geq 2-\frac{\log(4/3)}{\log(a^2-ab+b^2)+\log(4/3)}.
	\]
	In particular, we have that $SD(\{0,1,\infty\};-1)\geq\frac{\log(12)}{\log(4)}=1.79248{\dots}$.
\end{theorem}
Tao \cite[Theorem 1.3(i)]{Tao25}, building on observations in \cite{GGS+26}, previously showed that $2-\frac{c_2}{\log(2+\abs{a}+\abs{b})}\leq SD(\{0,1,\infty\};\frac{a}{b})\leq2-\frac{c_1}{\log(2+\abs{a}+\abs{b})}$ for constants $c_2>c_1>0$. \cref{thm:sd_improvement} gives an explicit version of the lower bound with what we believe to be a better constant. In the asymptotic regime where $b\to\infty$ and $\frac{a}{b}\to\alpha$ for some $\alpha\in\RR$, this also recovers a corrected and improved version of \cite[Theorem 1.4]{Tao25}.

The proof of this result works by first transferring to a ``homogeneous'' version of Pohoata and Zakharov, then to a ``continuous homogeneous'' version on which we use a Gaussian ansatz. Let $SD_{\mathsf{h}}(R;s)$ be the infimum of all $\alpha\geq1$ such that
\[
	H[\pi_s(X,Y)]
	\leq \alpha\max_{r\in R} H[\pi_r(X,Y)] - \frac{\alpha-1}{2}H[X,Y]
\]
for all random variables $(X,Y)$ on $\ZZ^2$ with finite support. Then Pohoata and Zakharov \cite[Theorem 1]{PZ24} showed that (after a change of variables) $SD(R;s)=2-\frac{2}{SD_{\mathsf{h}}(R;s)+1}$.

For a slope $r$, let $\tilde\pi_r(x,y)\coloneqq n\pi_r(x,y)$ where $n$ is the least positive integer such that $nr\in\ZZ\cup\{\infty\}$, i.e.\@ $\tilde\pi_r(x,y)=bx+ay$ if $r=\frac{a}{b}$ in lowest terms with $b>0$, and $\tilde\pi_\infty(x,y)=y$. Let $SD_{\mathsf{ch}}(R;s)$ be the infimum of all $\alpha\geq1$ such that
\[
	h(\tilde\pi_s(X,Y))
	\leq \alpha\max_{r\in R} h(\tilde\pi_r(X,Y)) - \frac{\alpha-1}{2}h(X,Y)
\]
for all random variables $(X,Y)$ absolutely continuous on $\RR^2$ with $h(X,Y)$ and $h(\tilde\pi_r(X,Y))$ for all $r\in R\cup\{s\}$ finite, where $h(Z)$ denotes the differential entropy of the random variable $Z$. We will show that the homogeneous and continuous homogeneous versions of the sum-difference constant are equivalent.
\begin{theorem} \label{thm:disc_hom_equiv_cts_hom}
	Let $R\subset\QQ\cup\{\infty\}$ be a finite set with $\card{R}\geq2$ and $s\notin R$. Then $SD_{\mathsf{h}}(R;s)=SD_{\mathsf{ch}}(R;s)$.
\end{theorem}
The proof of this equivalence follows by taking random variables of one type that ``approximate'' random variables of the other type in some sense. More concretely, we show that modulo suitable transformations, the set of possible tuples of relevant entropies for $SD_{\mathsf{h}}(R;s)$ and the set of possible tuples of relevant entropies for $SD_{\mathsf{ch}}(R;s)$ have the same closure in $\RR^{\card{R}+2}$. Much of this was carried out in work of Makkuva and Wu \cite{MW18} and Pastore et al.\@ \cite{PLF+23}, but we provide an alternate presentation of the argument that is self-contained in our setting.

Using the equivalences in \cite[Theorem 1]{PZ24} and \cref{thm:disc_hom_equiv_cts_hom}, the proof of \cref{thm:sd_improvement} is immediate by taking $(X,Y)$ to be any two-dimensional Gaussian with $\Var(X)=\Var(Y)$ and $\Corr(X,Y)=-\frac{1}{2}$, which shows that $SD_{\mathsf{ch}}(\{0,1,\infty\};\frac{a}{b})\geq1+2\frac{\log(a^2-ab+b^2)}{\log(4/3)}$ (see calculations in \cref{sec:gaussians} for details).

In \cref{sec:preliminaries}, we provide preliminary definitions and notation. In \cref{sec:equivalences}, we prove \cref{thm:disc_hom_equiv_cts_hom}. In \cref{sec:gaussians}, we show that the Gaussian used above is the best possible Gaussian and conjecture that this is the best possible construction.

\section{Preliminaries} \label{sec:preliminaries}

This paper heavily uses notions from probability and entropy. For a more general overview of entropy, see \cite{PW25}; we briefly give the basics. We generally assume all entropies used are finite.

Write $\mathbf{X}\sim\ZZ^d$ to mean that $\mathbf{X}$ is a discrete random variable over $\ZZ^d$, and write $\mathbf{X}\sim\RR^d$ to mean that $\mathbf{X}$ is an absolutely continuous random variable over $\RR^d$. The \vocab{support} $\supp X$ of a random variable $X$ is the smallest set $S$ such that $\PP(X\in S)=1$ if $X$ is discrete, and the closure of the smallest set $S$ such that $\PP(X\in S)=1$ if $X$ is continuous. The size $\card{\supp X}$ refers to the measure of $\supp X$ in the ambient measure space; i.e.\@ the cardinality if $X$ is discrete and the Lebesgue measure if $X$ is absolutely continuous over Euclidean space.

For a discrete random variable $X$, let $f_X$ denote its probability mass function. The \vocab{(Shannon) entropy} of $X$ is defined as
\begin{align*}
	H[X]
	&\coloneqq \sum_{x\in\supp X} -f_X(x)\log f_X(x) \\
	&= \EE[-\log f_X(X)].
\end{align*}
For a random variable $Y$, the conditional entropy of $X$ given $Y$ is defined as
\[
	H[X\mid Y]
	\coloneqq \sum_{y\in\supp Y} f_Y(y)H[X\mid Y=y]
\]
if $Y$ is discrete and
\[
	H[X\mid Y]
	\coloneqq \int_{\supp Y} f_Y(y)H[X\mid Y=y] \d y
\]
if $Y$ is absolutely continuous. The \vocab{mutual information} of $X$ and $Y$ is defined as
\[
	I(X:Y)
	\coloneqq H[X]-H[X\mid Y].
\]
The \vocab{Kullback--Leibler (KL) divergence} of $X$ to $Y$ is defined as\footnote{KL divergence is conventionally defined as a comparison between the two probability measures, but to simplify notation we define it in terms of the random variables.}
\begin{align*}
	\DKL(X \Mid Y)
	&\coloneqq \sum_{x\in\supp X} f_X(x)\log\frac{f_X(x)}{f_Y(x)} \\
	&= \EE[\log f_X(X)-\log f_Y(X)] \\
	&= \EE[-\log f_Y(X)]-H[X]
\end{align*}
if $Y$ is discrete. Note that this is only finite if $\supp X\subseteq\supp Y$. Some basic properties of entropy are (assuming $X$ and $Y$ are both discrete):
\begin{itemize}
	\item (nonnegativity) $H[X]\geq0$;
	\item (uniform bound) $H[X]\leq\log\card{\supp X}$ with equality if and only if $X$ is uniform on its support;
	\item (chain rule) $H[X,Y]=H[X]+H[Y\mid X]=H[Y]+H[X\mid Y]$;
	\item (subadditivity) $H[X,Y]\leq H[X]+H[Y]$ (equivalently $H[X\mid Y]\leq H[X]$ or $I(X:Y)\geq0$) with equality if and only if $X$ and $Y$ are independent;
	\item (function) if $g$ is a function on $\supp X$, then $H[g(X)]\leq H[X]$ with equality if and only if $g$ is injective (in particular $H$ is invariant under nonzero scaling and translation); and
	\item (nonnegativity of KL divergence) $\DKL(X\Mid Y)\geq0$.
\end{itemize}

For an absolutely continuous random variable $X$, let $f_X$ denote its probability density function. The \vocab{differential entropy} of $X$ is defined as\footnote{By convention we take $0\log0=0$.}
\begin{align*}
	h(X)
	&\coloneqq \int_{\supp X} -f_X(x)\log f_X(x) \d x \\
	&= \EE[-\log f_X(X)].
\end{align*}
For a random variable $Y$, the conditional differential entropy of $X$ given $Y$, the mutual information of $X$ and $Y$, and the KL divergence of $X$ to $Y$ are defined in the same way as conditional entropy, mutual information, and KL divergence above. Some basic properties of differential entropy are (assuming $X$ and $Y$ are both continuous):
\begin{itemize}
	\item (uniform bound) $h(X)\leq\log\card{\supp X}$ with equality if and only if $X$ is uniform on its support;
	\item (chain rule) $h(X,Y)=h(X)+h(Y\mid X)=h(Y)+h(X\mid Y)$;
	\item (subadditivity) $h(X,Y)\leq h(X)+h(Y)$ (equivalently $h(X\mid Y)\leq h(X)$ or $I(X:Y)\geq0$) with equality if and only if $X$ and $Y$ are independent;
	\item (affine transformation) if $\mathbf{X}\sim\RR^d$, $A\in\RR^{d\times d}$ is an invertible linear transformation, and $\mathbf{t}\in\RR^d$, then $h(A\mathbf{X}+\mathbf{t})=h(\mathbf{X})+\log\abs{\det A}$ (in particular if $a\in\RR\setminus\{0\}$ then $h(a\mathbf{X})=h(\mathbf{X})+d\log\abs{a}$); and
	\item (nonnegativity of KL divergence) $\DKL(X\Mid Y)\geq0$.
\end{itemize}
Notably, differential entropy is \emph{not} nonnegative and is \emph{not} preserved under arbitrary bijections. In fact, differential entropy can be $-\infty$ even with compact support.

An additional property we will use is that mutual information is symmetric, i.e.\@ $I(X:Y)=I(Y:X)$, regardless of if $X$ and $Y$ are discrete or continuous. This follows from the chain rule if $X$ and $Y$ are both of the same type, but the same argument usually used to deduce the chain rule also gives this in the mixed case.

A lesser-cited property we will use is that KL divergence is lower semicontinuous \cite[Theorem 4.9]{PW25}: if $X_n$ and $Y_n$ are sequences of random variables that converge weakly to $X$ and $Y$, respectively, then
\[
	\liminf_{n\to\infty} \DKL(X_n\Mid Y_n)
	\geq \DKL(X\Mid Y).
\]
In particular, this holds true if $X_n$ and $Y_n$ converge uniformly to $X$ and $Y$, respectively.

\section{An entropy approximation result} \label{sec:equivalences}

In this section, we establish a chain of equivalences which show that the original discrete homogeneous inequality is equivalent to the continuous homogeneous inequality. This is doable through a combination of results and arguments found in work of Makkuva and Wu \cite{MW18} and Pastore et al.\@ \cite{PLF+23}, but for thoroughness and self-containedness we present a proof that relies more heavily on entropic properties.

We do this in three steps:
\begin{enumerate}[(1)]
	\item Reduce to the compact support case.
	\item Approximate a continuous random variable with a discrete one.
	\item Approximate a discrete random variable with a continuous one.
\end{enumerate}
We do this in a much more general setting. Fix a finite\footnote{Most of the arguments in this section can be made to work when the set of matrices considered is allowed to be infinite, but for simplicity we omit this case because we do not need it for our application.} set $\mathcal{A}$ of $\ZZ$-surjective\footnote{By $\ZZ$-surjective, we mean surjective when taken as a linear map on $\ZZ$-modules. This is different from having full row rank, i.e.\@ being $\RR$-surjective, because $\RR$-surjective integer matrices can still have $\ZZ$-image of nontrivial index.} integer matrices with $d$ columns, containing the identity $I_d$. For a random variable $\mathbf{X}\sim\ZZ^d$, define its \vocab{entropy tuple} to be $L(\mathbf{X})\coloneqq(H[A\mathbf{X}])_{A\in\mathcal{A}}$. For a random variable $\mathbf{X}\sim\RR^d$, define its entropy tuple to be $\ell(\mathbf{X})\coloneqq(h(A\mathbf{X}))_{A\in\mathcal{A}}$. Let $\mathbf{r}\coloneqq(\#\operatorname{rows}(A))_{A\in\mathcal{A}}$.
\begin{remark}
	The matrices used in the definition of $SD_{\mathsf{ch}}(R;s)$ are the identity matrix and $\begin{bmatrix} a & b \end{bmatrix}$ for $a$ and $b$ relatively prime, both of which are $\ZZ$-surjective. The reason for restricting the matrices we work with to be $\ZZ$-surjective is that these are the matrices that ``play nicely'' with entropy convergence. For invertible square matrices $A'$ we have that $H[A'\mathbf{X}]=H[\mathbf{X}]$, and for square matrices $A'$ with determinant $\pm1$, we have that $h(A'\mathbf{X})=h(\mathbf{X})$. The following standard fact, which can be shown by taking the Smith or Hermite normal form, states that the possible marginals of $A'\mathbf{X}$ are precisely $A\mathbf{X}$ for $A$ that are $\ZZ$-surjective.
	\begin{fact} \label{fact:completion_of_Z_surjective}
		Let $A\in\ZZ^{k\times d}$ with $k\leq d$. Then $A$ can be completed to a matrix $\begin{bmatrix} A \\ B \end{bmatrix}\in\GL_d(\ZZ)$ if and only if $A$ is $\ZZ$-surjective.
	\end{fact}
\end{remark}
The main general approximation result is the following equality of closures.
\begin{theorem} \label{thm:closure_equalities}
	The four sets
	\begin{align*}
		\set{cL(\mathbf{X})+t\mathbf{r} &\cst \text{$c\in\RR_{>0}$, $t\in\RR$, $\mathbf{X}\sim\ZZ^d$ with finite support}} \\
		\set{cL(\mathbf{X})+t\mathbf{r} &\cst \text{$c\in\RR_{>0}$, $t\in\RR$, $\mathbf{X}\sim\ZZ^d$ with $H[\mathbf{X}]<\infty$}} \\
		\set{c\ell(\mathbf{X})+t\mathbf{r} &\cst \text{$c\in\RR_{>0}$, $t\in\RR$, $\mathbf{X}\sim\RR^d$ with compact support and $\abs{h(\mathbf{X})}<\infty$}} \\
		\set{c\ell(\mathbf{X})+t\mathbf{r} &\cst \text{$c\in\RR_{>0}$, $t\in\RR$, $\mathbf{X}\sim\RR^d$ with $\abs{h(A\mathbf{X})}<\infty$ for all $A\in\mathcal{A}$}}
	\end{align*}
	have the same closure in $\RR^{\mathcal{A}}$.
\end{theorem}
\begin{remark}
	The entropy conditions in each of the four sets are equivalent to the (differential) entropies of $A\mathbf{X}$ being finite for all $A\in\mathcal{A}$. Indeed:
	\begin{itemize}
		\item If $\mathbf{X}\sim\ZZ^d$ with finite support, then $A\mathbf{X}$ also has finite support and thus finite entropy.
		\item If $\mathbf{X}\sim\ZZ^d$ with $H[\mathbf{X}]<\infty$, then $H[A\mathbf{X}]\leq H[\mathbf{X}]<\infty$.
		\item Suppose $\mathbf{X}\sim\RR^d$ with compact support and $\abs{h(\mathbf{X})}<\infty$. Let $A$ be a $\ZZ$-surjective integer matrix. By \cref{fact:completion_of_Z_surjective}, we can complete $A$ to some $\begin{bmatrix} A \\ B \end{bmatrix}\in\GL_d(\ZZ)$. By compact support, we have $h(A\mathbf{X})<\infty$ and $h(B\mathbf{X})<\infty$. Then $h(A\mathbf{X})+h(B\mathbf{X})\geq h(A\mathbf{X},B\mathbf{X})=h(\mathbf{X})$ implies that $h(A\mathbf{X})>-\infty$. So $h(A\mathbf{X})$ is finite. 
	\end{itemize}
\end{remark}

The equality of closures of the first and fourth sets are enough to imply the desired equivalence of inequalities.
\begin{proof}[Proof of \cref{thm:disc_hom_equiv_cts_hom}]
	Suppose
	\[
		H[\pi_s(X,Y)]
		\leq \alpha\max_{r\in R} H[\pi_r(X,Y)] - \frac{\alpha-1}{2}H[X,Y]
	\]
	holds for all random variables $(X,Y)\sim\ZZ^2$ with finite support. Let $(X,Y)\sim\RR^2$ with $\abs{h(X,Y)}<\infty$ and $\abs{h(\tilde\pi_r(X,Y))}<\infty$ for all $r\in R\cup\{s\}$. By the closure result, there exist sequences $(X_n,Y_n)\sim\ZZ^2$ of random variables with finite support, $c_n\in\RR_{>0}$, and $t_n\in\RR$ such that $c_nH[X_n,Y_n]+2t_n\to h(X,Y)$ and $c_nH[\tilde\pi_r(X_n,Y_n)]+t_n\to h(\tilde\pi_r(X,Y))$ for all $r\in R\cup\{s\}$. We have that
	\begin{align*}
		c_nH[\pi_s(X_n,Y_n)]+t_n
		&\leq c_n\left(\alpha\max_{r\in R} H[\pi_r(X_n,Y_n)] - \frac{\alpha-1}{2}H[X_n,Y_n]\right) + t_n \\
		&= \alpha\max_{r\in R} (c_nH[\pi_r(X_n,Y_n)]+t_n) - \frac{\alpha-1}{2}(c_nH[X_n,Y_n]+2t_n).
	\end{align*}
	Noting that $H[\pi_r(X_n,Y_n)]=H[\tilde\pi_r(X_n,Y_n)]$ and taking limits gives that
	\[
		h(\tilde\pi_s(X,Y))
		\leq \alpha\max_{r\in R} h(\tilde\pi_r(X,Y)) - \frac{\alpha-1}{2}h(X,Y)
	\]
	as desired. The other direction follows from an identical argument.
\end{proof}
More generally, the same argument shows the following.
\begin{theorem} \label{thm:general_ineq_equiv}
	Let $F\colon\RR^{\mathcal{A}}\to\RR$ be continuous and satisfy $F(c\mathbf{v}+t\mathbf{r})=cF(\mathbf{v})$ for all $\mathbf{v}\in\RR^{\mathcal{A}}$, $c\in\RR_{>0}$, and $t\in\RR$. Then the following are equivalent:
	\begin{itemize}
		\item $F(L(\mathbf{X}))\geq0$ for all $\mathbf{X}\sim\ZZ^d$ with finite support;
		\item $F(L(\mathbf{X}))\geq0$ for all $\mathbf{X}\sim\ZZ^d$ with $H[\mathbf{X}]<\infty$;
		\item $F(\ell(\mathbf{X}))\geq0$ for all $\mathbf{X}\sim\RR^d$ with compact support and $\abs{h(\mathbf{X})}<\infty$; and
		\item $F(\ell(\mathbf{X}))\geq0$ for all $\mathbf{X}\sim\RR^d$ with $\abs{h(A\mathbf{X})}<\infty$ for all $A\in\mathcal{A}$.
	\end{itemize}
\end{theorem}

In the following three subsections, we execute the three steps of the plan. In particular, \cref{prop:cmpt_supp_approx,prop:fin_supp_approx,prop:disc_approx_to_cts,prop:cts_approx_to_disc} combine to prove \cref{thm:closure_equalities}.

\subsection{Reduction to compact support} \label{ssec:discrete_equivalence_continuous_equivalence}

We show that the finite/compact support sets are dense in the more general sets. We clearly have containment of the first set in the second set and containment of the third set in the fourth set. So the main part is to show that tuples in the larger set can be approximated by tuples in the smaller set. We do this by taking larger and larger truncations of a random variable to get the desired approximation. We show this only for the continuous case, though the proof for the discrete case is identical except with differential entropy replaced by entropy. This is a direct application of the following lemma.
\begin{lemma} \label{lem:disc_conditioning_lemma}
	Let $\mathbf{Z}\sim\RR^k$ with $\abs{h(\mathbf{Z})}<\infty$, and let $E_n$ be a sequence of events such that $\PP(E_n)\to1$. Then $h(\mathbf{Z}\mid E_n)\to h(\mathbf{Z})$.
\end{lemma}
\begin{proof}
	For shorthand, let $f=f_{\mathbf{Z}}$ and $f_n=f_{\mathbf{Z}\mid E_n}$. Then
	\[
		h(\mathbf{Z}\mid E_n)
		= \EE[-\log f(\mathbf{Z})\mid E_n] - \DKL((\mathbf{Z}\mid E_n) \Mid \mathbf{Z}).
	\]
	Note that
	\[
		f_n(\mathbf{z})
		= \frac{f(\mathbf{z})\PP(E_n \mid \mathbf{Z}=\mathbf{z})}{\PP(E_n)}
		\leq \frac{f(\mathbf{z})}{\PP(E_n)}
	\]
	so
	\[
		\DKL((\mathbf{Z}\mid E_n) \Mid \mathbf{Z})
		= \EE\left[\log f_n(\mathbf{Z})-\log f(\mathbf{Z}) \mid E_n\right]
		\leq -\log\PP(E_n).
	\]
	Combined with $\DKL((\mathbf{Z}\mid E_n) \Mid \mathbf{Z})\geq0$ this gives that
	\[
		\log\PP(E_n)
		\leq h(\mathbf{Z}\mid E_n)-\EE[-\log f(\mathbf{Z})\mid E_n]
		\leq 0.
	\]
	Since $\PP(E_n)\to1$, it suffices to show that $\EE[-\log f(\mathbf{Z})\mid E_n]\to h(Z)$. Let $W=-\log f(\mathbf{Z})$, so we want to show that $\EE[W\mid E_n]\to \EE[W]$. Again using $\PP(E_n)\to1$, it suffices to show that $\EE[W\ind_{E_n^\comp}]\to0$. For $t>0$, write
	\[
		\lvert\EE[W\ind_{E_n^\comp}]\rvert
		\leq \EE[\lvert W\rvert\ind_{E_n^\comp}]
		= \EE[\lvert W\rvert\ind_{E_n^\comp}(\ind_{\lvert W\rvert\leq t}+\ind_{\lvert W\rvert>t})]
		\leq \PP(E_n^\comp)t+\EE[\lvert W\rvert\ind_{\lvert W\rvert>t}].
	\]
	Since $\EE[W]=h(\mathbf{Z})$ is finite, we can pick $t$ such that $\EE[\lvert W\rvert\ind_{\lvert W\rvert>t}]<\eps/2$, then for all $n$ large enough we have $\PP(E_n^\comp)t<\eps/2$ so $\lvert\EE[W\ind_{E_n^\comp}]\rvert<\eps$ as desired.
\end{proof}
\begin{remark} \label{rmk:smooth_bump_instead_of_events}
	We can equivalently show the same result for $[0,1]$-valued functions on $\RR^k$ with expectation tending to $1$ rather than events. That is, let $g_n\colon\RR^k\to[0,1]$ be a sequence of measurable functions such that $\EE[g_n(\mathbf{Z})]\to 1$. Let $\mathbf{Z}_n\sim\RR^k$ be defined by $f_{\mathbf{Z}_n}=\frac{1}{\EE[g_n(\mathbf{Z})]}g_nf_{\mathbf{Z}}$. Then $h(\mathbf{Z}_n)\to h(\mathbf{Z})$. This is useful if, for example, one wishes to work within the class of random variables with smooth density.
	
	This is implied by \cref{lem:disc_conditioning_lemma} by letting $U\sim\Unif([0,1])$ be independent of $\mathbf{Z}$ and setting $E_n$ be the event that $g_n(\mathbf{Z})\geq U$, and the lemma follows from this version by taking $g_n(\mathbf{z})=\PP(E_n\mid\mathbf{Z}=\mathbf{z})$.
\end{remark}
\begin{proposition} \label{prop:cmpt_supp_approx}
	Let $\mathbf{X}\sim\RR^d$ with $\abs{h(A\mathbf{X})}<\infty$ for all $A\in\mathcal{A}$. Then there exists a sequence $\mathbf{X}_n\sim\RR^d$ of random variables with compact support and $\abs{h(\mathbf{X}_n)}<\infty$ such that $\ell(\mathbf{X}_n)\to\ell(\mathbf{X})$.
\end{proposition}
\begin{proof}
	Let $E_n=\{\norm{\mathbf{X}} \leq n\}$, and let $\mathbf{X}_n$ have distribution given by $\mathbf{X}\mid E_n$. Then $A\mathbf{X}_n$ has distribution given by $A\mathbf{X}\mid E_n$, so \cref{lem:disc_conditioning_lemma} implies that $h(A\mathbf{X}_n)\to h(A\mathbf{X})$ for all $A\in\mathcal{A}$ as desired.
\end{proof}
This gives that the closures of the third and fourth sets are the same. As mentioned above, the closures of the first and second sets are the same by an identical argument.
\begin{proposition} \label{prop:fin_supp_approx}
	Let $\mathbf{X}\sim\ZZ^d$ with $H[\mathbf{X}]<\infty$. Then there exists a sequence $\mathbf{X}_n\sim\ZZ^d$ of random variables with finite support such that $L(\mathbf{X}_n)\to L(\mathbf{X})$.
\end{proposition}

\subsection{Approximating continuous with discrete} \label{ssec:disc_approx_to_cts}

To show that the third set is contained in the closure of the first set, we discretize a continuous random variable by taking finer and finer grid samples, collecting the entirety of a small cube around the grid points. That is, we round $\mathbf{X}$ down to a grid point in $(\frac{1}{n}\ZZ)^d$, then scale up to $\ZZ^d$. Quantitatively, this is given by $\lfloor n\mathbf{X}\rfloor$ (where the floor is taken component-wise).

We first record a calculation which allows us to use a continuous random variable as a proxy for $A\lfloor n\mathbf{X}\rfloor$ for easier comparison to $A\mathbf{X}$.
\begin{lemma} \label{lem:cts_embed_of_disc}
	Let $\mathbf{Z}\sim\ZZ^k$ with finite support and $n\in\NN$. Let $\mathbf{U}\sim\Unif([0,1)^k)$ be independent of $\mathbf{Z}$, and set $\widetilde{\mathbf{Z}}=\frac{\mathbf{Z}+\mathbf{U}}{n}$. Then $h(\widetilde{\mathbf{Z}})=H[\mathbf{Z}]-k\log n$. Furthermore, $\widetilde{\mathbf{Z}}$ has the maximum differential entropy among $\widehat{\mathbf{Z}}\sim\RR^k$ with compact support such that $\lfloor n\widehat{\mathbf{Z}}\rfloor=\mathbf{Z}$.
\end{lemma}
\begin{proof}
	We have that
	\begin{align*}
		h(\widetilde{\mathbf{Z}})
		&= h(\widetilde{\mathbf{Z}} \mid \mathbf{Z}) + I(\widetilde{\mathbf{Z}} : \mathbf{Z}) \\
		&= h(\mathbf{U}/n) + H[\mathbf{Z}] - H[\mathbf{Z} \mid \widetilde{\mathbf{Z}}] \\
		&= \log(1/n^k) + H[\mathbf{Z}]
	\end{align*}
	because $\widetilde{\mathbf{Z}}$ determines $\lfloor n\widetilde{\mathbf{Z}}\rfloor = \mathbf{Z}$.
	
	Let $\widehat{\mathbf{Z}}\sim\RR^k$ with compact support such that $\lfloor n\widehat{\mathbf{Z}}\rfloor=\mathbf{Z}$. By a similar calculation, we have that
	\[
		h(\widehat{\mathbf{Z}})
		= h(\widehat{\mathbf{Z}} \mid \mathbf{Z}) + H[\mathbf{Z}].
	\]
	For any fixed $\mathbf{z}\in\supp\mathbf{Z}$, we have that $\widehat{\mathbf{Z}} \mid (\mathbf{Z} = \mathbf{z})$ and $\widetilde{\mathbf{Z}} \mid (\mathbf{Z} = \mathbf{z})$ are both random variables on $\set{\mathbf{y}\in\RR^k \cst \lfloor n\mathbf{y}\rfloor=\mathbf{z}}$, with the latter being the uniform distribution, so $h(\widehat{\mathbf{Z}} \mid \mathbf{Z}=\mathbf{z})\leq h(\widetilde{\mathbf{Z}} \mid \mathbf{Z}=\mathbf{z})$ and hence $h(\widehat{\mathbf{Z}} \mid \mathbf{Z})\leq h(\widetilde{\mathbf{Z}} \mid \mathbf{Z})$. It follows that $h(\widehat{\mathbf{Z}})\leq h(\widetilde{\mathbf{Z}})$.
\end{proof}
We also record a case of upper semicontinuity for differential entropy.
\begin{lemma} \label{lem:limsup_behavior}
	Let $\widetilde{\mathbf{Z}}_n\sim\RR^k$ be a sequence of random variables with compact support that converge uniformly to $\mathbf{Z}\sim\RR^k$. Then
	\[
		\limsup_{n\to\infty} h(\widetilde{\mathbf{Z}}_n)
		\leq h(\mathbf{Z}).
	\]
	Let $\widetilde{\mathbf{W}}_n\sim\RR^{k'}$ be another sequence of random variables with compact support such that $(\widetilde{\mathbf{Z}}_n,\widetilde{\mathbf{W}}_n)\sim\RR^{k+k'}$ converges uniformly to $(\mathbf{Z},\mathbf{W})\sim\RR^{k+k'}$. Then
	\[
		\limsup_{n\to\infty} h(\widetilde{\mathbf{W}}_n\mid\widetilde{\mathbf{Z}}_n)
		\leq h(\mathbf{W}\mid\mathbf{Z}).
	\]
\end{lemma}
\begin{proof}
	Let $S$ denote the union of the supports of $\mathbf{Z}$ and all of the $\widetilde{\mathbf{Z}}_n$. Since each $\widetilde{\mathbf{Z}}_n$ is uniformly boundedly different from $\mathbf{Z}$, each $\supp\widetilde{\mathbf{Z}}_n$ is uniformly boundedly different from $\supp\mathbf{Z}$, so $S$ is bounded. Let $\mathbf{U}_S\sim\Unif(S)$ be independent of everything else. Then
	\begin{align*}
		h(\widetilde{\mathbf{Z}}_n) &= \log\card{S} - \DKL(\widetilde{\mathbf{Z}}_n \Mid \mathbf{U}_S) \\
		h(\mathbf{Z}) &= \log\card{S} - \DKL(\mathbf{Z} \Mid \mathbf{U}_S),
	\end{align*}
	so the first inequality follows from lower semicontinuity of KL divergence.
	
	Let $T$ denote the union of the supports of $\mathbf{W}$ and all of the $\widetilde{\mathbf{W}}_n$. As before, $T$ is bounded, so we can let $\mathbf{U}_T\sim\Unif(T)$ be independent of everything else. Then
	\begin{align*}
		h(\widetilde{\mathbf{W}}_n\mid\widetilde{\mathbf{Z}}_n) &= \log\card{T} - \DKL(\widetilde{\mathbf{Z}}_n,\widetilde{\mathbf{W}}_n \Mid \widetilde{\mathbf{Z}}_n,\mathbf{U}_T) \\
		h(\mathbf{W}\mid\mathbf{Z}) &= \log\card{T} - \DKL(\mathbf{Z},\mathbf{W} \Mid \mathbf{Z},\mathbf{U}_T),
	\end{align*}
	so the second inequality again follows from lower semicontinuity of divergence.
\end{proof}
\begin{proposition} \label{prop:disc_approx_to_cts}
	Let $\mathbf{X}\sim\RR^d$ with compact support and $\abs{h(\mathbf{X})}<\infty$. Then there exists a sequence $\mathbf{X}_n\sim\ZZ^d$ of random variables with finite support such that $L(\mathbf{X}_n)-\mathbf{r}\log n\to \ell(\mathbf{X})$.
\end{proposition}
\begin{proof}
	Let $\mathbf{X}_n=\lfloor n\mathbf{X}\rfloor$. We will show that for every $\ZZ$-surjective $A\in\ZZ^{k\times d}$, we have that $H[A\mathbf{X}_n]-k\log n\to h(A\mathbf{X})$.
	
	Let $\mathbf{U}\sim\Unif([0,1)^k)$ be independent of $\mathbf{X}$, and set $\widetilde{\mathbf{Y}}_n=\frac{A\lfloor n\mathbf{X}\rfloor+\mathbf{U}}{n}$. By \cref{lem:cts_embed_of_disc}, we have that $h(\widetilde{\mathbf{Y}}_n)=H[A\mathbf{X}_n]-k\log n$. So it suffices to show that $h(\widetilde{\mathbf{Y}}_n)\to h(A\mathbf{X})$. Note that $\widetilde{\mathbf{Y}}_n=A\mathbf{X}+\frac{\mathbf{U}-A\{n\mathbf{X}\}}{n}\to A\mathbf{X}$ uniformly, so upper semicontinuity gives that $\ds\limsup_{n\to\infty} h(\widetilde{\mathbf{Y}}_n)\leq h(A\mathbf{X})$. This actually works for any $\RR$-surjective $A\in\ZZ^{k\times d}$.
	
	It suffices to show that $\ds\liminf_{n\to\infty} h(\widetilde{\mathbf{Y}}_n)\geq h(A\mathbf{X})$. We show this in three steps: first for $A=I_d$, then for $A\in\GL_d(\ZZ)$, then for any $\ZZ$-surjective $A$.
	
	Let $\widetilde{\mathbf{X}}_n=\frac{\lfloor n\mathbf{X}\rfloor+\mathbf{U}'}{n}$ where $\mathbf{U}'\sim\Unif([0,1)^d)$ is independent of $\mathbf{X}$. By \cref{lem:cts_embed_of_disc} with $\mathbf{Z}=\lfloor n\mathbf{X}\rfloor$, we have that $h(\widetilde{\mathbf{X}}_n)\geq h(\mathbf{X})$.
	
	Next, we show the result for arbitrary $A\in\GL_d(\ZZ)$ by bijecting to the identity case. Note that
	\[
		h(\widetilde{\mathbf{Y}}_n)
		= H[A\lfloor n\mathbf{X}\rfloor]-d\log n
		= H[\lfloor n\mathbf{X}\rfloor]-d\log n
		= h(\widetilde{\mathbf{X}}_n)
	\]
	and $h(A\mathbf{X})=h(\mathbf{X})$ because $A$ is invertible with determinant $\pm1$, so this case just follows directly from the identity case.
	
	Finally, we show the result for all $\ZZ$-surjective $A\in\ZZ^{k\times d}$ by completing to a matrix in $\GL_d(\ZZ)$. We can no longer use \cref{lem:cts_embed_of_disc} because $\lfloor nA\mathbf{X}\rfloor\neq A\lfloor n\mathbf{X}\rfloor$ in general. We must use the $\ZZ$-surjectivity of $A$. By \cref{fact:completion_of_Z_surjective}, take a completion $\begin{bmatrix} A \\ B \end{bmatrix}\in\GL_d(\ZZ)$. Let $\mathbf{V}\sim\Unif([0,1)^{d-k})$ be independent of everything else, and set $\widetilde{\mathbf{Z}}_n=\frac{B\lfloor n\mathbf{X}\rfloor+\mathbf{V}}{n}$. We similarly have that $\widetilde{\mathbf{Z}}_n$ converges uniformly to $B\mathbf{X}$. By the $\GL_d(\ZZ)$ case, we have that $h(\widetilde{\mathbf{Y}}_n,\widetilde{\mathbf{Z}}_n)\to h(A\mathbf{X},B\mathbf{X})$. By upper semicontinuity, we have that $\ds\limsup_{n\to\infty} h(\widetilde{\mathbf{Z}}_n\mid\widetilde{\mathbf{Y}}_n)\leq h(B\mathbf{X}\mid A\mathbf{X})$. Thus
	\begin{align*}
		\liminf_{n\to\infty} h(\widetilde{\mathbf{Y}}_n)
		&= \liminf_{n\to\infty} h(\widetilde{\mathbf{Y}}_n,\widetilde{\mathbf{Z}}_n)-h(\widetilde{\mathbf{Z}}_n\mid\widetilde{\mathbf{Y}}_n) \\
		&= h(A\mathbf{X},B\mathbf{X}) - \limsup_{n\to\infty} h(\widetilde{\mathbf{Z}}_n\mid\widetilde{\mathbf{Y}}_n) \\
		&\geq h(A\mathbf{X},B\mathbf{X})-h(B\mathbf{X}\mid A\mathbf{X}) \\
		&= h(A\mathbf{X})
	\end{align*}
	as desired.
\end{proof}
\begin{remark}
	By multiplying by a suitable transformation, one has more generally that $H[A\lfloor n\mathbf{X}\rfloor]-k\log n\to h(A\mathbf{X})-\log[\ZZ^k\colon A\ZZ^d]$ for all $\RR$-surjective $A\in\mathbb{Z}^{k\times d}$.
\end{remark}
\begin{remark}
	For $A\in\GL_d(\ZZ)$, one can actually show that $f_{\widetilde{\mathbf{Y}}_n}\to f_{A\mathbf{X}}$ pointwise almost everywhere by the Lebesgue differentiation theorem, because $f_{\widetilde{\mathbf{Y}}_n}$ can be written as the average of $f_{A\mathbf{X}}$ over the shear of a small cube.
\end{remark}

\subsection{Approximating discrete with continuous} \label{ssec:cts_approx_to_disc}

Given $\mathbf{X}\sim\ZZ^d$, the natural way to embed it into $\RR^d$ is to add a little bit of noise. After taking linear combinations, this noise might contribute unwanted terms in the entropy calculation. So we need some control on the projections of the noise.

If one only seeks to prove an equivalence of inequalities, one can imagine doing this by making the noise a tiny version of some $\mathbf{Y}\sim\RR^d$ that ``almost achieves equality''.
\begin{lemma} \label{lem:disc_to_cts_direct}
	Let $\mathbf{X}\sim\ZZ^d$ with $H[\mathbf{X}]<\infty$. Let $\mathbf{Y}\sim\RR^d$ with compact support and $\abs{h(\mathbf{Y})}<\infty$ be independent of $\mathbf{X}$, and set $\mathbf{X}_\eps=\mathbf{X}+\eps\mathbf{Y}$ for $\eps>0$. Then for all $\RR$-surjective $A\in\ZZ^{k\times d}$, we have that $h(A\mathbf{X}_\eps)=H[A\mathbf{X}]+h(A\mathbf{Y})+k\log\eps$ whenever $\supp A\mathbf{Y}\subseteq(-\frac{1}{2\eps},\frac{1}{2\eps})^k$.
\end{lemma}
\begin{proof}
	By the support condition, we have that $A\mathbf{X}_\eps$ determines $A\mathbf{X}$, so
	\begin{align*}
		h(A\mathbf{X}_\eps)
		&= h(A\mathbf{X}_\eps\mid A\mathbf{X}) + I(A\mathbf{X}_\eps : A\mathbf{X}) \\
		&= h(\eps A\mathbf{Y}) + H[A\mathbf{X}] \\
		&= H[A\mathbf{X}]+h(A\mathbf{Y})+k\log\eps.
		\qedhere
	\end{align*}
\end{proof}
This control itself is enough when the inequality is of the form $F(\ell(\mathbf{X}))\geq0$ for subadditive continuous $F\colon\RR^{\mathcal{A}}\to\RR$, which is true of our primary inequalities of interest.
\begin{corollary} \label{cor:disc_to_cst_subadditive}
	Let $F\colon\RR^{\mathcal{A}}\to\RR$ be continuous and subadditive. If $F(\ell(\mathbf{X}))\geq0$ for all $\mathbf{X}\sim\RR^d$ with compact support and $\abs{h(\mathbf{X})}<\infty$, then $F(L(\mathbf{X}))\geq0$ for all $\mathbf{X}\sim\ZZ^d$ with finite support.
\end{corollary}
\begin{proof}
	Let $\mathbf{X}\sim\ZZ^d$ with finite support, $\mathbf{Y}\sim\RR^d$ with compact support and $\abs{h(\mathbf{Y})}<\infty$ be independent of $\mathbf{X}$, and set $\mathbf{X}_\eps=\mathbf{X}+\eps\mathbf{Y}$ and $\widetilde{\mathbf{X}}_\eps=\frac{1}{\eps}\mathbf{X}_\eps$ for $\eps>0$. By \cref{lem:disc_to_cts_direct}, we have that
	\[
		F(\ell(\widetilde{\mathbf{X}}_\eps))
		= F(\ell(\mathbf{X}_\eps)-\mathbf{r}\log\eps)
		\to F(L(\mathbf{X})+\ell(\mathbf{Y}))
	\]
	as $\eps\to0$. Let $\iota=\ds\inf_{\mathbf{Z}} F(\ell(\mathbf{Z}))$ where the infimum is taken over all $\mathbf{Z}\sim\RR^d$ with compact support and $\abs{h(\mathbf{Z})}<\infty$. Then $F(\ell(\widetilde{\mathbf{X}}_\eps))\geq\iota$ for all $\eps>0$, so $F(L(\mathbf{X})+\ell(\mathbf{Y}))\geq\iota$, so by subadditivity we have $F(L(\mathbf{X}))+F(\ell(\mathbf{Y}))\geq\iota$. Taking the infimum over $\mathbf{Y}$ gives that $F(L(\mathbf{X}))\geq0$ as desired.
\end{proof}
\begin{remark}
	If $F$ also satisfies the shift-invariance property that $F(\mathbf{v}+t\mathbf{r})=F(\mathbf{v})$ for all $\mathbf{v}\in\RR^{\mathcal{A}}$ and $t\in\RR$ as in \cref{thm:general_ineq_equiv}, then the argument can be simplified by working with $\mathbf{X}_\eps$ (which ``looks more like'' $\mathbf{X}$) directly instead of $\widetilde{\mathbf{X}}_\eps$.
\end{remark}
\begin{remark}
	At first glance, this argument shows the seemingly stronger result that if $\iota$ is finite, then $F(L(\mathbf{X}))\geq0$ for all $\mathbf{X}\sim\ZZ^d$ with finite support. But in fact, if $\iota$ is finite, then combining the argument above with \cref{prop:disc_approx_to_cts} implies that $\iota\geq0$.
\end{remark}
Though the argument above depends heavily on the function $F$, iterating this process is actually enough to get the approximation result we desire without referencing the target function.
\begin{proposition} \label{prop:cts_approx_to_disc}
	Let $\mathbf{X}\sim\ZZ^d$ with finite support. Then there exist a sequence $\mathbf{X}_n\sim\RR^d$ of random variables with compact support and $\abs{h(\mathbf{X}_n)}<\infty$ and a constant $t$ such that $\frac{1}{n}\ell(\mathbf{X}_n)+t\mathbf{r}\to L(\mathbf{X})$.
\end{proposition}
\begin{proof}
	Let $\mathbf{X}^{(i)}$ for $i\in\NN$ be i.i.d.\@ copies of $\mathbf{X}$, and let $\mathbf{Y}\sim\RR^d$ with compact support and $\abs{h(\mathbf{Y})}<\infty$ be independent of everything else. Let $b\geq2$ be to be determined. Define the recursion $\mathbf{X}_0=\mathbf{Y}$ and $\mathbf{X}_n=\mathbf{X}^{(n)}+\frac{1}{b}\mathbf{X}_{n-1}$.
	
	Let $A\in\ZZ^{k\times d}$ be $\RR$-surjective. Suppose that $\supp A\mathbf{X}$ and $\supp A\mathbf{Y}$ both lie in $(-r,r)^k$. Then by induction we have that $\supp A\mathbf{X}_n\subseteq(-r_n,r_n)^k$, where $r_n=(1+\frac{1}{b}+\frac{1}{b^2}+\dots+\frac{1}{b^{n-1}})r+\frac{1}{b^n}r<3r$. Thus $\supp A\mathbf{X}_n\subseteq(-3r,3r)^k$ for all $n$.
	
	Now \cref{lem:disc_to_cts_direct} implies that $h(A\mathbf{X}_n)=H[A\mathbf{X}]+h(A\mathbf{X}_{n-1})-k\log b$ if $b\geq6r$. Applying this recursion gives that $h(A\mathbf{X}_n)=nH[A\mathbf{X}] + h(A\mathbf{Y})-kn\log b$ if $b$ is large enough in terms of $A$. Take $b$ large enough so that this is true for all $A\in\mathcal{A}$. Then we have that
	\[
		\frac{1}{n}\ell(\mathbf{X}_n)+\mathbf{r}\log b
		= L(\mathbf{X})+\frac{1}{n}\ell(\mathbf{Y})
		\to L(\mathbf{X})
	\]
	as desired.
\end{proof}
\begin{remark}
	One can alternatively think about this construction as ``tensoring up'' the random variable to control the noise. We want to scale up the entropy of $\mathbf{X}$ to minimize the effect of the noise in the entropy calculation. The natural way to scale up entropy is by taking independent copies. We must work within fixed dimension though, so we can embed this by using essentially an injective Freiman homomorphism, e.g.\@ a base representation such as $b^n\mathbf{X}^{(n)}+b^{n-1}\mathbf{X}^{(n-1)}+\dots+b\mathbf{X}^{(1)}$ for $b$ large enough. Up to scaling, this is equivalent to the above construction.
\end{remark}
\begin{remark}
	This argument does not directly translate to the case where $\mathcal{A}$ is allowed to be infinite. One workaround is to define infinitely many sequences, one for each base $b$. That is, define $\mathbf{X}_{0,b}=\mathbf{Y}$ and $\mathbf{X}_{n,b}=\mathbf{X}^{(n)}+\frac{1}{b}\mathbf{X}_{n-1,b}$. Then take the diagonal sequence $\mathbf{X}_{n,n}$. Another workaround is to let the base grow with the sequence, i.e.\@ define $\mathbf{X}_n=\mathbf{X}^{(n)}+\frac{1}{n}\mathbf{X}_{n-1}$ instead. This corresponds to using ``base factorial'' representations.
\end{remark}

\section{Gaussian constructions} \label{sec:gaussians}

In this section, we show that \cref{thm:sd_improvement} is the best possible result coming from a Gaussian construction for $SD_{\mathsf{ch}}(\{0,1,\infty\};\frac{a}{b})$. The key property of Gaussians we will use is that linear combinations of its components are (real-valued) Gaussians. The differential entropy of a $d$-dimensional Gaussian with covariance matrix $\boldsymbol{\Sigma}$ is $\frac{1}{2}\log\det\boldsymbol{\Sigma} + \frac{d}{2}\log(2\pi e)$. As a result, all relevant differential entropies are finite.

\begin{theorem} \label{thm:class_optimum_over_cg}
	Let $a$ and $b$ be relatively prime integers with $\frac{a}{b}\notin\{0,1,\infty\}$. Let $\alpha^*=1+2\frac{\log(a^2-ab+b^2)}{\log(4/3)}$. Then
	\[
		h(aX+bY)
		\leq \alpha^*\max\{h(X),h(Y),h(X+Y)\} - \frac{\alpha^*-1}{2}h(X,Y)
	\]
	for all random variables $(X,Y)\sim\RR^2$ that are nondegenerate Gaussians. Furthermore, equality holds if and only if $\Var(X)=\Var(Y)$ and $\Corr(X,Y)=-\frac{1}{2}$.
\end{theorem}
\begin{proof}
	Let $(X,Y)\sim\RR^2$ be a nondegenerate Gaussian with covariance matrix
	\[
		\boldsymbol{\Sigma}
		= \begin{bmatrix} \sigma_X^2 & \rho\sigma_X\sigma_Y \\ \rho\sigma_X\sigma_Y & \sigma_Y^2 \end{bmatrix}
	\]
	for $\sigma_X>0$, $\sigma_Y>0$, and $-1<\rho<1$. We have that
	\begin{alignat*}{5}
		\det\boldsymbol{\Sigma} &= \sigma_X^2\sigma_Y^2(1-\rho^2) &&\implies& h(X,Y) &= \frac{1}{2}\log(\sigma_X^2\sigma_Y^2(1-\rho^2))+\log(2\pi e) \\
		\Var(X) &= \sigma_X^2 &&\implies& h(X) &= \frac{1}{2}\log\sigma_X^2+\frac{1}{2}\log(2\pi e) \\
		\Var(Y) &= \sigma_Y^2 &&\implies& h(Y) &= \frac{1}{2}\log\sigma_Y^2+\frac{1}{2}\log(2\pi e) \\
		\Var(X+Y) &= \sigma_X^2+2\rho\sigma_X\sigma_Y+\sigma_Y^2 &&\implies& h(X+Y) &= \frac{1}{2}\log(\sigma_X^2+2\rho\sigma_X\sigma_Y+\sigma_Y^2)+\frac{1}{2}\log(2\pi e) \\
		\Var(aX+bY) &= a^2\sigma_X^2+2ab\rho\sigma_X\sigma_Y+b^2\sigma_Y^2 &&\implies& h(aX+bY) &= \frac{1}{2}\log(a^2\sigma_X^2+2ab\rho\sigma_X\sigma_Y+b^2\sigma_Y^2)+\frac{1}{2}\log(2\pi e).
	\end{alignat*}
	Thus we wish to show that
	\[
		\frac{1}{2}\log(a^2\sigma_X^2+2ab\rho\sigma_X\sigma_Y+b^2\sigma_Y^2)
		\leq \frac{\alpha^*}{2}\log\max\{\sigma_X^2,\sigma_Y^2,\sigma_X^2+2\rho\sigma_X\sigma_Y+\sigma_Y^2\} - \frac{\alpha^*-1}{4}\log(\sigma_X^2\sigma_Y^2(1-\rho^2)),
	\]
	equivalently
	\[
		\frac{2\log(a^2\sigma_X^2+2ab\rho\sigma_X\sigma_Y+b^2\sigma_Y^2)-\log(\sigma_X^2\sigma_Y^2(1-\rho^2))}{2\log\max\{\sigma_X^2,\sigma_Y^2,\sigma_X^2+2\rho\sigma_X\sigma_Y+\sigma_Y^2\}-\log(\sigma_X^2\sigma_Y^2(1-\rho^2))}
		\leq \alpha^*.
	\]
	The left hand side is an objective function that we wish to maximize.
	
	Let $M=\max\{\sigma_X^2,\sigma_Y^2,\sigma_X^2+2\rho\sigma_X\sigma_Y+\sigma_Y^2\}$, $x=\sigma_X^2/M$, $y=\sigma_Y^2/M$, $z=(\sigma_X^2+2\rho\sigma_X\sigma_Y+\sigma_Y^2)/M$, and $t=xy(1-\rho^2)$. The objective is now
	\[
		\frac{\log(a^2x+2ab\rho\sqrt{xy}+b^2y)-\frac{1}{2}\log(xy(1-\rho^2))}{-\frac{1}{2}\log(xy(1-\rho^2))}
		= 1+2\frac{\log(a^2x+2ab\rho\sqrt{xy}+b^2y)}{-\log t}.
	\]
	The parameters satisfy $0<x\leq1$, $0<y\leq 1$, $0<z\leq1$, $z=x+2\rho\sqrt{xy}+y$, and $t>0$. For an upper bound on $t$, note that
	\[
		t
		= xy-\left(\frac{z-x-y}{2}\right)^2
		= \frac{1}{4}(yz+zx+xy)-\frac{1}{8}((y-z)^2+(z-x)^2+(x-y)^2)
		\leq \frac{3}{4}
	\]
	with equality precisely when $x=y=z=1$. So $0<t\leq3/4$. In particular, $-\log t>0$.
	
	We first finish the proof in the case that $\frac{a}{b}<0$. Note that $\abs{\rho\sqrt{xy}}=\sqrt{xy-t}$, so
	\[
		a^2x+2ab\rho\sqrt{xy}+b^2y
		\leq a^2x-2ab\sqrt{xy-t}+b^2y
		\leq a^2-2ab\sqrt{1-t}+b^2,
	\]
	so the objective function is at most $1+2\frac{\log(a^2-2ab\sqrt{1-t}+b^2)}{-\log t}$. This function is increasing\footnote{Indeed, the derivative in $t$ is $\frac{2}{(-\log t)^2}\left(\frac{\frac{ab}{\sqrt{1-t}}(-\log t)}{a^2-2ab\sqrt{1-t}+b^2} + \frac{\log(a^2-2ab\sqrt{1-t}+b^2)}{t}\right)$. We have that $-\log t\leq\frac{1}{t}-1$, so $\frac{\frac{ab}{\sqrt{1-t}}(-\log t)}{a^2-2ab\sqrt{1-t}+b^2} \geq \frac{1}{t}\cdot\frac{ab\sqrt{1-t}}{a^2-2ab\sqrt{1-t}+b^2} > -\frac{1}{2t}$ while $\frac{\log(a^2-2ab\sqrt{1-t}+b^2)}{t} \geq \frac{\log2}{t}$, so the derivative is at least $\frac{2\log2-1}{t(-\log t)^2}>0$.} in $t$ for $0<t<1$, so from $t\leq3/4$ it follows that the objective function is at most $\alpha^*$. So the inequality is true when $\frac{a}{b}$ is negative. Equality requires $x=y=z=1$, which gives $\Var(X)=\Var(Y)$ and $\Corr(X,Y)=-\frac{1}{2}$.
	
	Now we show how this implies the result regardless of the sign of $\frac{a}{b}$. Let $Z=-X-Y$. Applying the current result three different times gives:
	\begin{itemize}
		\item If $\frac{a}{b}<0$, then $h(aX+bY)\leq\alpha^*\max\{h(X),h(Y),h(X+Y)\} - \frac{\alpha^*-1}{2}h(X,Y)$.
		\item If $\frac{-b}{a-b}<0$, then $h(-bZ+(a-b)X)\leq\alpha^*\max\{h(Z),h(X),h(Z+X)\} - \frac{\alpha^*-1}{2}h(Z,X)$.
		\item If $\frac{b-a}{-a}<0$, then $h((b-a)Y-aZ)\leq\alpha^*\max\{h(Y),h(Z),h(Y+Z)\}-\frac{\alpha^*-1}{2}h(Y,Z)$.
	\end{itemize}
	Because $\frac{a}{b}\cdot\frac{-b}{a-b}\cdot\frac{b-a}{-a}=-1$, we are always in at least one of these cases. All of the conclusions are equivalent to $h(aX+bY)\leq\alpha^*\max\{h(X),h(Y),h(X+Y)\} - \frac{\alpha^*-1}{2}h(X,Y)$, so we are done.
\end{proof}
\begin{remark}
	One can translate this back to the setting of discrete random variables with finite support by backtracking through the constructions in \cref{sec:equivalences}. Because the Gaussian density is sufficiently smooth, the result is essentially a truncated discrete Gaussian, i.e.\@ the distribution on a finite grid with weights $\exp(-\lambda(x^2+xy+y^2))$ for some scale $\lambda$.
\end{remark}

\subsection{Are Gaussians best?}

This Gaussian construction is suggested by the observations in \cite{GGS+26} that various constructions for lower bounds on $SD(R;s)$ found by AlphaEvolve looked roughly like truncated discrete Gaussians. In attempts to numerically optimize $SD_h(\{0,1,\infty\};-1)$, the best distributions that we found fit very well to a Gaussian and were only slightly worse than the best Gaussians, with error decreasing as the grid size increased. This behavior was also observed for arbitrary $SD_h(\{0,1,\infty\};\frac{a}{b})$, but not for $\card{R}\geq4$. We conjecture that the Gaussian guess is in fact correct for $\card{R}=3$.
\begin{conjecture} \label{conj:sd_gaussian_conj}
	Let $a$ and $b$ be relatively prime integers with $\frac{a}{b}\notin\{0,1,\infty\}$. Then
	\[
		SD\left(\{0,1,\infty\};\frac{a}{b}\right)
		= 2-\frac{\log(4/3)}{\log(a^2-ab+b^2)+\log(4/3)}.
	\]
\end{conjecture}
This conjecture is stronger than a modified form of a conjecture made by Tao in the asymptotic regime where $b\to\infty$ and $\frac{a}{b}\to\alpha$ \cite[page 5]{Tao25} (see \cref{sec:tao_correction}). If correct, this conjecture would place the three-slope sum-difference inequality among a wide class of Gaussian comparison entropy inequalities.

\section*{Acknowledgements}

The author would like to thank Freddie Manners for mentorship, suggesting this problem, and many helpful discussions and suggestions. The author would also like to thank Matthew Ho for useful references in information theory.

\subsection*{Concurrent work}

On the same day the author uploaded a draft of this paper to GitHub, the GitHub user singletaps also uploaded a note showing that $SD(\{0,1,\infty\};-1)\geq\frac{\log12}{\log4}$ \cite{ST26}.

\subsection*{AI declaration}

No AI tools were used to develop any of the mathematical content of this paper. Various versions of ChatGPT Sol/Astra were used for literature search, numerical optimization code, and proofreading.

\bibliographystyle{amsalpha}
\bibliography{references}

\appendix

\section{A correction and improvement to \cite[Theorem 1.4]{Tao25}} \label{sec:tao_correction}

In this appendix, we note a correction to \cite[Theorem 1.4]{Tao25} mentioned in \cite{ven26} and make the constant explicit. For $\alpha\in\RR$, define
\[
	c_\alpha
	\coloneqq \inf_{X,Y} 2\max\{h(X),h(Y),h(X+Y)\}-h(X+\alpha\lfloor Y\rfloor,\{Y\})
\]
where the infimum is taken over all $(X,Y)\sim\RR^2$ with compact support, smooth density, and all relevant differential entropies finite. Note that for $0\leq y<1$ we have that
\[
	f_{X+\alpha\lfloor Y\rfloor,\{Y\}}(x,y)
	= \sum_{j\in\ZZ} f_{X,Y}(x-\alpha j,y+j),
\]
so the density of $(X+\alpha\lfloor Y\rfloor,\{Y\})$ is the ``folded'' version of the density of $(X,Y)$ as defined in \cite{Tao25}.
\begin{theorem}[Corrected version of {\cite[Theorem 1.4]{Tao25}}] \label{thm:tao_correction}
	Let $\alpha\in\RR$. Then
	\[
		SD\left(\{0,1,\infty\};\frac{a}{b}\right)
		\geq 2-\frac{c_\alpha+o(1)}{\log b}
	\]
	as $a$ and $b$ range through relatively prime integers with $b\to\infty$ and $\frac{a}{b}\to\alpha$.
\end{theorem}
The correction comes in the definition of $c_\alpha$, which was incorrect in \cite{Tao25} because of an error in the final substitution. The original definition of $c_\alpha$ as the infimum of $h(X+\alpha\lfloor Y\rfloor,\{Y\})-\max\{h(X),h(Y),h(X+Y)\}$ actually results in a value of $-\infty$ by taking $(\eps X,\eps Y+\frac{1}{2})$ as $\eps\to0$ for any $(X,Y)$.

Using an entropic Brascamp--Lieb inequality of Carlen and Cordero-Erausquin, we can compute the constant $c_\alpha$ explicitly, which is independent of $\alpha$.
\begin{proposition} \label{prop:c_alpha_computation}
	For all $\alpha\in\RR$, we have that $c_\alpha=\frac{1}{2}\log\frac{4}{3}$.
\end{proposition}
\begin{proof}
	Observe that
	\begin{align*}
		h(X+\alpha\lfloor Y\rfloor,\{Y\})
		&= h(X+\alpha\lfloor Y\rfloor,\{Y\}\mid\lfloor Y\rfloor) + I(X+\alpha\lfloor Y\rfloor,\{Y\}:\lfloor Y\rfloor) \\
		&= h(X,Y\mid\lfloor Y\rfloor) + H[\lfloor Y\rfloor] - H[\lfloor Y\rfloor \mid X+\alpha\lfloor Y\rfloor,\{Y\}] \\
		h(X,Y)
		&= h(X,Y\mid\lfloor Y\rfloor) + I(X,Y:\lfloor Y\rfloor) \\
		&= h(X,Y\mid\lfloor Y\rfloor) + H[\lfloor Y\rfloor],
	\end{align*}
	so $h(X+\alpha\lfloor Y\rfloor,\{Y\})=h(X,Y)-H[\lfloor Y\rfloor \mid X+\alpha\lfloor Y\rfloor,\{Y\}]$. Thus
	\[
		c_\alpha
		= \inf_{X,Y} 2\max\{h(X),h(Y),h(X+Y)\}-h(X,Y)+H[\lfloor Y\rfloor \mid X+\alpha\lfloor Y\rfloor,\{Y\}].
	\]
	Define
	\begin{align*}
		c^* &\coloneqq \inf_{X,Y} 2\max\{h(X),h(Y),h(X+Y)\}-h(X,Y) \\
		c^*_{\mathsf{s}} &\coloneqq \inf_{X,Y} \frac{2}{3}(h(X)+h(Y)+h(X+Y))-h(X,Y)
	\end{align*}
	where the infimum is taken over all $(X,Y)\sim\RR^2$ with compact support, smooth density, and all relevant differential entropies finite. As mentioned in \cref{rmk:smooth_bump_instead_of_events}, the results in \cref{ssec:discrete_equivalence_continuous_equivalence} also hold if we assume that the continuous random variables have smooth density as well. So in $c^*$ and $c^*_{\mathsf{s}}$ we can instead take the infimum over all $(X,Y)\sim\RR^2$ with smooth density and all relevant differential entropies finite. By an entropic Brascamp--Lieb inequality given in \cite[Theorem 3.1]{CCE09}, in $c^*_{\mathsf{s}}$ we can also instead take the infimum over all $(X,Y)\sim\RR^2$ that are nondegenerate Gaussians. We show in fact that $c_\alpha=c^*=c^*_{\mathsf{s}}=\frac{1}{2}\log\frac{4}{3}$.
	\begin{itemize}
		\item We clearly have $c_\alpha\geq c^*\geq c^*_{\mathsf{s}}$.
		\item $c_\alpha\leq c^*$: Take any $(X,Y)\sim\RR^2$ with compact support, smooth density, and all relevant differential entropies finite. Let $\eps>0$ be such that $\supp Y\subseteq(-\frac{1}{2\eps},\frac{1}{2\eps})$. Let $X_\eps=\eps X$ and $Y_\eps=\eps Y+\frac{1}{2}$ so that $\supp Y_\eps\subseteq(0,1)$. Then
		\begin{align*}
			c_\alpha
			&\leq 2\max\{h(X_\eps),h(Y_\eps),h(X_\eps+Y_\eps)\}-h(X_\eps,Y_\eps)+H[\lfloor Y_\eps\rfloor \mid X_\eps+\alpha\lfloor Y_\eps\rfloor,\{Y_\eps\}] \\
			&= 2\max\{h(X),h(Y),h(X+Y)\}-h(X,Y).
		\end{align*}
		\item $c^*\leq\frac{1}{2}\log\frac{4}{3}$: Take $(X,Y)$ to be any Gaussian with $\Var(X)=\Var(Y)$ and $\Corr(X,Y)=-\frac{1}{2}$.
		\item $c^*_{\mathsf{s}}=\frac{1}{2}\log\frac{4}{3}$: Similarly to the proof of \cref{thm:class_optimum_over_cg}, we seek the minimum of
		\[
			\frac{1}{3}\log(\sigma_X^2\sigma_Y^2(\sigma_X^2+2\rho\sigma_X\sigma_Y+\sigma_Y^2))-\frac{1}{2}\log(\sigma_X^2\sigma_Y^2(1-\rho^2))
			= \frac{1}{3}\log\left(\frac{\sigma_X^2+2\rho\sigma_X\sigma_Y+\sigma_Y^2}{\sigma_X\sigma_Y(1-\rho^2)^{3/2}}\right)
		\]
		for $\sigma_X>0$, $\sigma_Y>0$, and $-1<\rho<1$. We have that
		\[
			\frac{\sigma_X^2+2\rho\sigma_X\sigma_Y+\sigma_Y^2}{\sigma_X\sigma_Y(1-\rho^2)^{3/2}}
			\geq \frac{2+2\rho}{(1-\rho^2)^{3/2}}
			\geq \frac{8}{3\sqrt{3}}
		\]
		with equality when $\sigma_X=\sigma_Y$ and $\rho=-\frac{1}{2}$.
		\qedhere
	\end{itemize}
\end{proof}

As a result, \cref{thm:sd_improvement} in the asymptotic regime where $b\to\infty$ and $\frac{a}{b}\to\alpha$ recovers \cite[Theorem 1.4]{Tao25} with the corrected definition and actual value of $c_\alpha$. Furthermore, \cref{conj:sd_gaussian_conj} in the same asymptotic regime would imply the ``[tentative] conjecture'' made by Tao that \cite[Theorem 1.4]{Tao25} is actually an asymptotic equality.

\end{document}